\documentclass[12pt]{amsart}
\usepackage[utf8]{inputenc}
\usepackage{amsthm}
\usepackage{amsmath}
\usepackage{amssymb}
\usepackage{comment}
\usepackage[margin=1.2in]{geometry}

\usepackage[T1]{fontenc}
\usepackage{enumitem}
\usepackage{setspace}
\usepackage{microtype}
\usepackage{cite}
\usepackage{tikz}
\usetikzlibrary{decorations.pathreplacing}

\allowdisplaybreaks

\usepackage[colorlinks=true, pdfstartview=FitV, linkcolor=blue, citecolor=blue, urlcolor=blue]{hyperref}

\newtheorem{theorem}{Theorem}[section]
\newtheorem{definition}[theorem]{Definition}
\newtheorem{lemma}[theorem]{Lemma}
\newtheorem{prop}[theorem]{Proposition}
\newtheorem{corollary}[theorem]{Corollary}

\numberwithin{equation}{section}

\providecommand{\C}{\mathbb C}

\providecommand{\N}{\mathbb N}
\providecommand{\Q}{\mathbb Q}
\providecommand{\R}{\mathbb R}
\providecommand{\Z}{\mathbb Z}

\providecommand{\sZ}{\mathcal{Z}}

\title[Additive Energy for Squares]{A Note on Additive Energy for Squares in Arithmetic Progressions}

\author{Adam Cushman}
\address{Dept. of Mathematics \\
Indiana University \\
 Bloomington, IN, 47405-7106, USA}
\email{acushma@iu.edu}

\author{Jacob Glidewell}
\address{Dept. of Mathematics \\
Indiana University \\
 Bloomington, IN, 47405-7106, USA}
\email{jaglide@iu.edu}

\begin{document}

\begin{abstract}
    We establish an additive energy estimate for squares in arithmetic progressions. As an immediate consequence, every arithmetic progression of length $N$ contains at most $O_\epsilon(N^{\frac{1}{2}+\epsilon})$ squares. This gives a direct proof (without any $abc$ input) of Rudin's conjecture up to $N^\epsilon$-losses.
\end{abstract}

\maketitle
%\tableofcontents

\section*{AI Declaration}
The proof was originally generated by GPT-6.2 Astra, on December 4th 2026. The arguments have been refined to the current version. This note is human-written to explain the arguments. 

\section{Introduction}\label{sec:Intro}
Let $S=\{n^2: n\in \N\}$ and  $$Q(N;q,a)= |\{n\in [0,N)\cap \Z : a+qn \in S\}|.$$ Define $$Q(N)=\max_{a\in \Z, q\in \N}Q(N; q,a).$$ Rudin asked whether $Q(N)\lesssim\sqrt N$ \cite{Rudin}. Bombieri,
Granville and Pintz \cite{BGP} obtained the bound $$Q(N)\lesssim N^{2/3}(\log N)^{O(1)},$$ and Bombieri and Zannier \cite{BZ}
obtained the improvement $$Q(N)\lesssim N^{3/5}(\log N)^{O(1)}.$$ Recently, Kravatskiy \cite{Kravatskiy} showed that the $abc$-conjecture implies $Q(N)\lesssim\sqrt{N}$, without any $N^\epsilon$-loss. Hence, Rudin's conjecture is now resolved, given OpenAI's solution to the $abc$-conjecture \cite{OpenAI2026abc}. Our goal is to give a more direct proof, albeit with $N^\epsilon$-losses. We now state our main theorem.

\begin{theorem}\label{thm:main}
    For $a\in \Z$, $q\in \N$, let $A\subset \{a+qn\in S : n\in [0,N)\cap \Z\}$. For every $\epsilon>0$, we have $$E(A) = |\{(a_1, a_2, a_3, a_4)\in A^4 : a_1-a_2 = a_3-a_4\}| \lesssim_\epsilon N^\epsilon |A|^2,$$ where the implicit constant is independent of $a,q,N$.
\end{theorem}

As an immediate corollary, we have the following estimate which gives Rudin's conjecture, up to $N^\epsilon$-losses.

\begin{corollary}
    For every $\epsilon>0$, $Q(N)\lesssim_\epsilon N^{\frac{1}{2}+\epsilon}$.
\end{corollary}

\begin{proof}
    Fix $\epsilon>0$ and let $$A=\{a+qn\in S : n\in [0,N)\cap \Z\}.$$ By Cauchy-Schwarz, $|A|^4 \lesssim |A+A|\cdot E(A)$. Since $A$ is in an arithmetic progression of length $N$, $$|A+A|\le 2N.$$ By Theorem \ref{thm:main}, we get $|A|^4 \lesssim_\epsilon N^{1+2\epsilon} |A|^{2}$. We rearrange to get $$|A|=Q(N; q,a)\lesssim_\epsilon N^{\frac{1}{2}+\epsilon}.$$ Since the constant is independent of $N, q,a$ by Theorem \ref{thm:main}, we get  $Q(N)\lesssim_\epsilon N^{\frac{1}{2}+\epsilon}$.
\end{proof}

By the same proof, we also get a lower bound on the sumset of $A$.

\begin{corollary}\label{cor:sumset}
    Let $A$ be as in Theorem \ref{thm:main}. For every $\epsilon>0$, $|A+A|\gtrsim_\epsilon N^{-\epsilon}|A|^2$.
\end{corollary}

It is conjectured by Chang \cite{Chang2004} and Ruzsa (see \cite[Section 3]{CillerueloGranville2007}) that one can replace the \(N^{\epsilon}\)-losses in Theorem \ref{thm:main} and Corollary \ref{cor:sumset} respectively with \(|A|^{\epsilon}\), with no condition about lying in an arithmetic progression. 

Finally, the additive energy estimate directly implies a $\Lambda(4)$ estimate by standard arguments.

\begin{corollary}
    Let $A$ be as in Theorem \ref{thm:main}. For every $\epsilon>0$, $$\left\|\sum_{n\in A}c_n e(nx)\right\|_{L^4[0,1]}\lesssim_\epsilon N^\epsilon \|c_n\|_{\ell^2(A)},$$ for coefficients $c_n\in \C$.
\end{corollary}

The outline of this note is as follows. For the remainder of Section \ref{sec:Intro}, we state our notation, give a brief history of this problem, and give a heuristic outline of the proof of Theorem \ref{thm:main}. In Section \ref{sec:Reductions}, we reduce to the special case when $a$ and $q$ are coprime, with a further restriction if $q$ is even. In Section \ref{sec:MapToCurve}, we show how counting pairs in $A$ reduces to counting rational points on a quartic curve. In Section \ref{sec:DivisorRestriction}, we give the proof of Theorem \ref{thm:main}, conditional on the rational point counting in Section \ref{sec:CountingTheCurve}. Finally, in Section \ref{sec:CountingTheCurve}, we count the rational points on the quartic equation with bounded coefficients.

\subsection{Notation}
We use $\N=\{1, 2, 3, \ldots\}$ and $\Z = \{\ldots, -2, -1, 0, 1, 2, \ldots\}$. For a finite set $A$, we let $|A|$ be its size. For $d\in \N$, we write $\tau(d)$ to be the number of divisors $k|d$ with $k\in \N$ and $\omega(d)$ the number of prime divisors $p|d$. For $t\in \R$, we write $e(t)=e^{2\pi i t}.$

For inequalities, we write $A\lesssim B$ or $A=O(B)$ if there exists a universal constant $c>0$ such that $A\le cB$. Further, we write $A=O(N^{o(1)})$ when for every  $\epsilon>0$, $A=O_\epsilon(N^{\epsilon})$.

\subsection{Prior Work}

We do not claim to give a complete history of the problem. For a more thorough history, see \cite{ErdosGraham1980} and \cite{CillerueloGranville2007}. As we mentioned above, this question was first investigated by Rudin \cite{Rudin} to study the $\Lambda(4)$ property of the squares. 

Prior to this year, the main progress was due to Bombieri--Granville--Pintz \cite{BGP} and then Bombieri--Zannier \cite{BZ} who proved $$Q(N)\lesssim N^{2/3}(\log N)^{O(1)},\quad Q(N)\lesssim N^{3/5}(\log N)^{O(1)},$$ respectively.

Bourgain--Demeter \cite{BourgainDemeter2018} observed that a simple argument gives $$Q(N; q,a)\lesssim \tau(q) N^{1/2}.$$ Moreover, by an induction argument, they prove a similar bound for higher degree polynomials in arithmetic progressions. For the higher degree problem, also see \cite{HajduPapp2022}.

Recently, Kravatskiy \cite{Kravatskiy} gave a conditional result that $Q(N)\lesssim \sqrt{N}$ follows from the $abc$-conjecture or slightly weaker $abc$-type estimates. The argument we give here is inspired by \cite{Kravatskiy}, especially the reduction to solution counting on quartic equations with bounded coefficients. Kravatskiy's arguments can also prove Theorem \ref{thm:main}, using \(abc\) to prove the stronger result that any sum in \(A + A\) has \(O (N^{o(1)})\) representations. For other recent progress, see \cite{Cheng2026} and \cite{Nilsson2026Powers}. 

During the development of this note, Demeter \cite{Demeter2026} showed the sharp $\Lambda(4)$ estimate: $$\left\|\sum_{n=1}^N c_ne(n^2x)\right\|_{L^4[0,1]}\lesssim (\log N)^{1/4}\|c_n\|_{\ell^2},$$ which uses similar methods regarding the distribution of prime factors in certain factoring identities. On the following day, Lewko \cite{Lewko2026} and Wang--Xiong \cite{WangXiong2026} established similar results. 

\subsection{Outline of the Proof}\label{subsec:Outline}
We now outline the ideas behind Theorem \ref{thm:main}. Let us assume that \(\gcd(a,q) = 1\) and for simplicity that \(q\) is odd; see Section \ref{sec:Reductions}. Since \(\gcd(a,q) = 1\), every element of \(A\) is coprime to \(q\). 

For \(d \geq 1\), let \(\mathcal{Z}_d\) be the set of pairs \(\pi = (r,s)\) of positive integers with \(r^2 , s^2 \in A\), for which \(r ^2 - s ^2 = d q\). Theorem \ref{thm:main} immediately follows from the bound
\[
\sum_{d \geq 1} |\mathcal{Z} _d| ^2 \lesssim _{\epsilon} N^{\epsilon} |A| ^2
.\]
In the first part of the argument, we show that by tracking prime factors of \(q\), the pairs \(\pi \in \mathcal{Z} _d \) can be counted by rational points on a family of diagonal quartics; see Proposition \ref{prop:quartic-injection}. This argument is a modified version of Kravatskiy's argument \cite{Kravatskiy}. In the second part, we find that the energy is supported on a family of \(O(N^{o(1)})\) many such quartics. We outline both parts below. Finally, for any fixed quartic, there are few rational points on it; see Lemma \ref{lem:CurveCount}.

\bigskip
Let \((r,s) \in \mathcal{Z}_d \), so that \((r + s) (r - s) = d q\). Since all elements of \(A\) are coprime to \(q\), for any prime \(p \mid q\), note that \(p\) can only divide one of \(r + s\) or \(r - s\). Thus, for \(p^{f}\mid \mid q\), and for any such pair \(\pi = (r,s)\), let \(\epsilon_{p}(\pi) \in \left\{ -1 , 1 \right\}  \) be such that
\[
r \equiv \epsilon_{p} (\pi) s \pmod{p^{f}}
.\]
See Definition \ref{def:psign}. This already gives \( |\mathcal{Z}_d | \leq \tau(d) 2^{\omega(q)} = N^{o(1)} 2^{\omega(q)}\) pairs, uniformly in \(d\), which can be useful if \(q\) has few prime divisors.

\medskip
Now, suppose that \(\pi = (r,s)\), \(\zeta = (v,w)\) are distinct pairs in \(\mathcal{Z}_d \). Let \(d'\) be such that $$r^2 - v^2 = d' q = s ^2 - w^2,$$ and observe the identity (see \eqref{eq:dd'q^2})
\[
    (rw + sv) (rw - sv) = (rw)^{2} - (sv)^{2} = - d d' q ^{2}
.\]
Again by coprimality, a prime \(p \mid q\) can divide only one of the terms $rw\pm vs$. Moreover, this is determined by the signs \(\epsilon_p(\pi) ,\epsilon_p(\zeta)\). Let \(U = U(\pi , \zeta )\) be the product of \(p^{f}\) for which \(p^{f} \mid \mid q\) and \(\epsilon_{p} (\pi ) \epsilon_{p} (\zeta )= - 1\). Lemma \ref{lem:two-pairs} shows that we may write
\begin{equation} \label{eq:sum-diff}
rw + sv = B U^{2}  ,\qquad rw - vs = C (q / U)^{2}
,\end{equation}
where \(B\), \(C\) are integers with \(\left\lvert B C \right\rvert = \left\lvert d d' \right\rvert < N^{2}\).

\bigskip
Note that \(U\) records the changes of sign between two pairs. As we pass through any four pairs \(\pi_{1} , \pi_{2} , \pi_{3} , \pi_{4} \) and back to \(\pi_{1} \), the sign \(\epsilon_{p}(\pi_i) \) changes an even number of times, for every \(p\). Lemma \ref{lem:cycle} then shows that
\begin{equation} \label{eq:loop}
U(\pi_{1} , \pi_{2} ) \, U(\pi_{2} , \pi_{3} ) \, U(\pi_{3} , \pi_{4} ) \, U(\pi_{4} , \pi_{1} ) \in S
.\end{equation}
We fix three representations of the difference \(d q\), say \(\pi_{i} = (r_{i} , s _{i} ) \in \mathcal{Z} _{d} \), so that we may eliminate \(v,w\) from \eqref{eq:sum-diff}. Let us define \(B_{i}=B(\pi_i, \zeta) \), the \(B\) from \eqref{eq:sum-diff} corresponding to \(\pi_{i} , \zeta\). After eliminating \(v,w\), we get a conic in the \(U\) terms, which by \eqref{eq:loop} is actually a quartic. Indeed, the two variables of the conic are themselves squares of rational numbers, say \(X^{2}\) and \(Y^{2}\), so that
\[
C_1 B_{1} X ^{4} + C_2 B_{2} Y ^{4} = - C_3 B_{3}
,\]
where \(\left\lvert C_{i}  \right\rvert < N^{2}\) are coefficients independent of \(\zeta\). See the proof of Proposition \ref{prop:quartic-injection}, in particular (\ref{eq:homogeneous-conic}) and (\ref{eq:loop-ratios}).

These kinds of curves are common in this literature, and arguments for bounding their solutions appear in \cite{BGP} and \cite{BZ}. In Section \ref{sec:CountingTheCurve}, since the coefficients of the above curve are smaller than \(N^{4}\), independently of \(q\), we show that  the curve has \(O(N^{o(1)})\) rational points on it. The point \((X,Y)\) indeed recovers \(\zeta\), so, for fixed \(B_{i}\), this bounds the number of \(\zeta\) in \(\mathcal{Z}_{d} \).

\bigskip
Now the issue is that \(B_{i} \) is not necessarily confined to \(O(N^{o(1)})\) values, since \(d'\) is varying as \(\zeta\) varies. The second innovation is that counting energy allows us to bypass this. The energy \(E(A)\) counts the tuples \((r,s,v,w)\) for which
\[
    r ^{2} - s ^{2} = d q = v ^{2} - w ^{2} , \qquad r^2 - v^2 = d' q = s ^2 - w^2
.\]
To track the primes of \(d'\), we use the identity
\[
2 (rw - sv) =  (r - v)(s + w)-(r + v)(s - w)
.\]
Let us see that if the primes of \(d'\) split in the same ratio on both sides of \((r-v)(r + v) = d' q = (s - w)(s + w)\), then \(d' \mid 2(rw - sv)\). In other words, all primes of \(d'\) are accounted for in \(rw - sv\), and hence in (\ref{eq:sum-diff}) we have \(B \mid 2d\).

For a fixed \(d'\), by pigeonholing, a proportion \(\tau (d') ^{-1} = N^{- o (1)}\) of the pairs \((r,v) \in \mathcal{Z}_{d'}\) take some value of \(\gcd(v-r , d')\). Squaring and reorganizing,
\[
| \mathcal{Z}_{d'} | ^{2} N^{- \epsilon} \lesssim _{\epsilon} | \{ (r,s,v,w) : d' \mid 2(rw-vs) \}| 
.\]
Summing over \(d'\) and regrouping, Lemma \ref{lem:restricting-B} proves
\[
E(A) N^{- \epsilon} \lesssim _{\epsilon} \left\lvert A \right\rvert ^{2} + |\left\{ (r,s,v,w) : B \mid 2d \right\}|
.\]

For fixed \(\pi_i\), the \(\zeta\) with all \(B_i \mid 2d\) inject into rational points on a family of \(N^{o(1)}\) many quartics. From here, we just interpolate Lemma \ref{lem:CurveCount} to obtain the main theorem.

\bigskip
\noindent
{\it Acknowledgments}. The first author would like to thank Shukun Wu and Ciprian Demeter for their advice on what to do with this manuscript. The second author would also like to thank Ciprian Demeter for introducing him to this problem, and exciting discussions surrounding Fourier-analytic technology related to this problem. Ultimately, these Fourier-analytic ideas were unnecessary.

\section{Preliminary Reductions}\label{sec:Reductions}

\begin{definition}
    We call \(r \in \mathbb{N} \) a \textbf{root} in \(A\) if \(r ^{2} \in A\).
\end{definition}

Assume we have proved Theorem \ref{thm:main} in the case when $\gcd(a,q)=1$ and if $q$ is even, the roots are either all $1$ or all $3$ modulo $4$.  

\subsection{Even $q$}
First, we will remove the additional restriction when $q$ is even. For $q$ even and $\gcd(a,q)=1$, consider $$A \subset \{a+qn\in S : n\in [0, N)\}.$$ Partition $A=A_1 \cup A_3$ where for $j\in \{1,3\}$, we define $A_j$ as the set of elements of $A$ whose roots are $j$ modulo $4$. By the assumed special case of Theorem \ref{thm:main}, we have $E(A_j) \lesssim N^{o(1)} |A_j|^2.$ By the triangle inequality, \begin{multline*}
    E(A)\le \left(E(A_1)^{1/4} +E(A_3)^{1/4} \right)^{4}\\\lesssim N^{o(1)}\left(|A_1|^{1/2}+|A_3|^{1/2}\right)^4\lesssim N^{o(1)} (|A_1|+|A_3|)^2=N^{o(1)}|A|^2.
\end{multline*}

\subsection{Reducing to coprime case}
Now, we will remove the coprime assumption. For a generic $a\in \Z$ and $q\in \N$, let $$\gcd(a,q)=c^2f,$$ where $f$ is square-free, and let $$a_0=\frac{a}{c^2f},\quad q_0= \frac{q}{c^2f}.$$ Then, any solution to $m^2=a+qn$ also satisfies $$fm_0^2= a_0+q_0n$$ where $m_0=\frac{m}{cf}$. Note that $$\gcd(q_0, f)|\gcd(q_0, a_0)=1,$$ so $\gcd(q_0, f)=1$. Hence, all the solutions $n$ satisfy $n\equiv -q_0^{-1}a_0\pmod{f}.$ So, we may write $n=r+fn_0$ for some $r$. This gives the equation $$a_1+q_0n_0=\frac{a_0+q_0r}{f}+q_0n_0=m_0^2.$$ Still, $\gcd(a_1, q_0)=1.$ Moreover, if $A_0 \subset\{a_1+q_0n_0\in S : n_0\in [0,N)\}$ is the set of squares $m_0^2$ which arise from our original $A$, then $$E(A)= E(A_0)\lesssim N^{o(1)}|A_0|^2= N^{o(1)}|A|^2.$$

\section{Reduction to the Quartic Curves}\label{sec:MapToCurve}

Let
\[
A \subset  \left\{ a + n q \in S : n \in [0,N) \right\} 
.\]
By the reductions in Section \ref{sec:Reductions}, we may assume that \(\gcd(a,q) = 1\), and hence that all points in \(A\) are coprime to \(q\). Also by Section \ref{sec:Reductions}, if \(q\) is even, we may further assume that all roots in \(A\) are in a single residue class modulo 4. Let us define \(\mathcal{Z} _{d} \) to be those pairs of roots whose difference contributes to the difference \(d\), i.e.
\[
\mathcal{Z} _{d} = \left\{ (r,s) : r ^{2} , s ^{2} \in A ,~  r ^{2} -  s ^{2} = d q  \right\} 
.\]
Any pair of roots $(r,s)$ is an element of $\sZ_d$ for some integer $d\in [-N,N]$. 

For any two roots \(r,s\), and any prime \(p \neq 2\) with \(p^{f} \mid \mid q\), we have that \(p^{f}\) divides \(r ^{2} - s ^{2}\), but \(p\) divides neither \(r\) nor \(s\). Hence, $p^f$ either divides $r+s$ or $r-s$.

\begin{definition}\label{def:psign}
    For each pair of roots \(\pi = (r,s)\), for \(p \neq 2\) with \(p^f \mid \mid q\), we define their \textbf{\(p\)-sign} \(\epsilon_{p} (\pi) \in \left\{ -1,1 \right\} \) by
\[
r \equiv \epsilon_{p} (\pi) s \pmod{p^{f}} 
.\]
For two pairs \(\pi,\zeta\), let us define
\[
U(\pi , \zeta) = \prod _{\substack{ p ^{f} \mid \mid q ,~ p \neq 2  \\ \epsilon_{p} (\pi)\epsilon_{p} (\zeta) = -1 }}  p^{f}
.\]
\end{definition}
We compare these signs across pairs of roots. 

\begin{lemma} \label{lem:two-pairs}
For \(d \geq 1\), let \(\pi = (r,s)\) and \(\zeta = (v,w)\) be distinct elements in \( \mathcal{Z} _{d} \) and let $U=U(\pi, \zeta)$. Let \(e = \gcd(2,q)\) record whether \(q\) is even. Then, there are nonzero integers \(B = B(\pi , \zeta)\), \(C = C(\pi , \zeta)\) with
\begin{equation} \label{eq:two-pairs}
rw + sv = e B \cdot U ^{2} ,\qquad  \left( rw - v s  \right)\cdot e = C \left( \frac{q}{U}  \right) ^{2}
,\end{equation}
where \(\gcd(B,q / U)= \gcd(C, U) = 1\), and \(\left\lvert BC \right\rvert  < N ^{2}\).
\end{lemma}

\begin{proof}
Let \(d'\) be such that
\[
r ^{2} - v ^{2} = d'q = s ^{2} - w ^{2}
.\]
Since \(\pi \neq \zeta\), note that $d^\prime\neq 0$. Observe the identity  \begin{multline}\label{eq:dd'q^2}
    (rw + sv)(rw - sv) = (rw)^{2} - (sv)^{2}\\ = (rw)^2-(rv)^2+(rv)^2-(sv)^2= -dqr^2+dqv^2= - d d' q ^{2}.
\end{multline}
The lemma essentially follows from splitting the factor of \(q ^{2}\) between $rw+sv$ and $rw-sv$.

Fix a prime \(p \neq 2\) with \(p^{f} \mid \mid q\). Since all elements of \(A\) are coprime to \(q\), \(p^{2f}\) must divide one of the \(rw \pm sv\). Furthermore, by comparing each factor modulo \(p^{f}\), we see that $p^{2f}$ divides \(rw + sv\) exactly when \(\epsilon_{p} (\pi) \epsilon_{p} (\zeta) = -1\), and \(rw - sv\) otherwise.

Thus, $$U^{2} \mid rw + sv.$$ This gives (\ref{eq:two-pairs}) when $q$ is odd. When $q$ is even, recall that all \(r,s,v,w\) are in the same class modulo $4$, so that \(rw + sv \equiv 2 \pmod{4} \). 

We note that \(BC = -d d'\), so that \(\left\lvert BC \right\rvert  < N ^{2}\). Finally, to see \(\gcd(B , q / U)= \gcd(C,U) = 1\), assume one  of them did not hold. Then, there would be an odd prime \(p\) which divides both \(rw \pm vs\), contradicting the coprimality between elements of \(A\) and \(q\).
\end{proof}

The key fact is that these \(U(\pi,\zeta)\) terms are essentially recording a sign flip between \(\pi,\zeta\). Thus, for a cycle of pairs \((\pi_{1} , \pi_{2} , \ldots , \pi_{k} , \pi_{1} )\), there are an even number of sign flips for every \(p\) and so, the product of the \(U(\pi_i, \pi_{i+1})\) is a square.

\begin{lemma} \label{lem:cycle}
Let \(k \geq 3\). For any pairs of roots \(\pi_{1} , \ldots , \pi_{k} \), we have
\[
U(\pi_{1} , \pi_{2} ) \cdots U(\pi_{k-1} , \pi_{k} ) U(\pi_{k} , \pi_{1} ) \in S
.\]
\end{lemma}

\begin{proof}
Fix some odd prime $p$ with \(p^f\mid \mid q\), and consider the sequence
\begin{equation*} \label{eq:sign-flips}
\epsilon_{p} (\pi_{1} ),\quad  \epsilon_{p} (\pi_{2} ),\quad  \ldots ,\quad  \epsilon_{p} (\pi_{k} ),\quad  \epsilon_{p} (\pi_{1} )
.\end{equation*} Recall \(p ^{f} \mid\mid  U(\pi_{i} , \pi_{i+1} )\) exactly when there is a sign flip at \((\epsilon_{p} (\pi_{i} ), \epsilon_{p} (\pi_{i+1} ))\); that is, exactly when $\epsilon_p(\pi_i)\epsilon_p(\pi_{i+1})=-1$.
Since the sequence starts and ends with $\epsilon_p(\pi_1)$, there must be an even number of sign flips, say $2n$. Therefore, $p^{2nf}$ is the largest prime power of $p$ dividing the product.
\end{proof}

As mentioned in the introduction, Lemma \ref{lem:cycle} allows us to upgrade the square in \eqref{eq:two-pairs} to a quartic. We find that we can do so by eliminating \(w,v\) with three copies of the additive equation in \eqref{eq:two-pairs}, but we accrue coefficients which vary with \(\zeta\). The following proposition states that with fixed coefficients, we have a strong count on the number of \(\zeta\). The content of Section \ref{sec:DivisorRestriction} is showing that we can essentially pigeonhole fixed coefficients.

\begin{prop} \label{prop:quartic-injection}
Let \(d \geq 1\) and let \(\pi_{1} , \pi_{2} , \pi _{3}  \in \mathcal{Z} _{d} \) be distinct. For nonzero integers \(b_{i}\), the set of \(\zeta \in \mathcal{Z} _{d}\) with \(B(\pi_{i} , \zeta) = b_i\) injects into rational points on the curve
\[
\alpha X^{4} + \beta Y^{4} = \gamma
\]
for some integers \(\alpha , \beta , \gamma\) with \(0 < \left\lvert \alpha \right\rvert , \left\lvert \beta \right\rvert , \left\lvert \gamma \right\rvert < N^{4}\).
\end{prop}

\begin{proof}
Fix $b_1, b_2, b_3$ nonzero integers. We count \(\zeta = (v,w) \in \mathcal{Z} _{d} \) with $B(\pi_i, \zeta)=b_i$. We first apply Lemma \ref{lem:two-pairs} for the pairs \((\pi_{1} , \zeta), (\pi_{2} , \zeta), (\pi_{3} , \zeta)\) to obtain the three equations
\[
r_{i} w + s _{i} v = e b_{i} U(\pi_{i} , \zeta)^{2}
.\]
We use these three equations to eliminate \(v,w\). We obtain
\begin{equation} \label{eq:determinant-expansion}
D_{23} b_1 U(\pi_{1} , \zeta)^{2} + D_{31} b_2 U(\pi_{2} , \zeta)^{2} + D_{12} b_3 U(\pi_{3} , \zeta)^{2} = 0
,\end{equation}
where
\[
D_{ij} = r_{i} s _{j}  - r_{j}s_{i}
.\]
By Lemma \ref{lem:two-pairs}, we get that each \(D_{ij} \) is of the form
\[
e D_{ij} = C(\pi_{i} ,\pi_{j} ) \left( \frac{q}{U(\pi_{i} , \pi_{j} )}  \right) ^{2}
.\]
Let $c_{ij}=C(\pi_i, \pi_j)$. Therefore, by eliminating factors of \(q^{2}\) and \(e\) from \eqref{eq:determinant-expansion}, we have
\begin{equation}\label{eq:homogeneous-conic}
    c_{23} b_1 \left( \frac{U(\pi_{1} , \zeta)}{U(\pi_{2} , \pi_{3} )}   \right) ^{2} + c_{31} b_2 \left( \frac{U(\pi_{2} ,\zeta)}{U(\pi_{3} ,\pi_{1} )}  \right) ^{2} + c_{12}  b_3 \left( \frac{U(\pi_{3} , \zeta )}{U(\pi_{1} , \pi_{2} ) }  \right) ^{2} = 0
\end{equation}
We will now use Lemma \ref{lem:cycle} to create fourth powers. In particular, we divide \eqref{eq:homogeneous-conic} by \((U(\pi_{3} , \zeta) / U(\pi_{1} , \pi_{2} )) ^{2}\). Now, consider the two remaining squared terms
\begin{equation} \label{eq:loop-ratios}
\frac{U (\pi_{1} , \zeta) U(\pi_{1} ,\pi_{2} )}{U(\pi_{2} , \pi_{3} ) U(\pi _{3} , \zeta)} , \qquad \frac{U (\pi_{2} , \zeta) U(\pi_{1} ,\pi_{2} )}{U(\pi_{3} , \pi_{1} ) U(\pi _{3} , \zeta)}.
\end{equation}
Note that by Lemma \ref{lem:cycle}, $$\frac{U (\pi_{1} , \zeta) U(\pi_{1} ,\pi_{2} )}{U(\pi_{2} , \pi_{3} ) U(\pi _{3} , \zeta)} =\frac{U (\pi_{1} , \zeta) U(\pi_{1} ,\pi_{2} )U(\pi_2, \pi_3)U(\pi_3, \zeta)}{U(\pi_{2} , \pi_{3} )^2 U(\pi _{3} , \zeta)^2} $$ is the
square of a rational number. The same argument holds for the other term in \eqref{eq:loop-ratios}.

Thus, their positive roots are rational points on the curve\begin{equation}\label{eq:quartic}
    c_{23}  b_1 X ^{4} + c_{31} b_2 Y^{4} = - c_{12} b_3.
\end{equation}
Note that all coefficients are nonzero with magnitudes at most \(N^{4}\) by the bound on \(C,B\) obtained from Lemma \ref{lem:two-pairs}. It only remains to show that \(\zeta = (v,w)\) can be recovered from a rational point on \eqref{eq:quartic}. Fix a rational solution \((X,Y)\). From $X$ alone, this uniquely determines  \(U (\pi_{1} , \zeta)  / U(\pi_{3} , \zeta)\). Consider the linear system
\[
r_{i} w + s _{i} v = e b_{i} U(\pi_{i} , \zeta)^{2} ,\qquad i \in \left\{ 1,3 \right\}.
\]
Since $\pi_1\neq \pi_3$, the determinant \(D_{13} \neq 0\) and so, this system has a unique solution. By dividing the equations by \(U(\pi_{3} , \zeta)^{2}\), we can solve for
\[
    \left(\frac{w}{ U(\pi_{3} ,\zeta)^{2}}, \frac{v}{ U(\pi_{3} ,\zeta)^{2}}\right)
.\]
This uniquely determines the ratio \(w / v\). Since \(\zeta \in \mathcal{Z} _{d} \), we have
\[
v ^{2} - w ^{2} = d q
,\]
which clearly determines \(\zeta = (v,w)\).
\end{proof}

\section{Restricting \(B(\pi, \zeta\) and Proof of Theorem \ref{thm:main}}\label{sec:DivisorRestriction}

We will find in Section \ref{sec:CountingTheCurve} that there are few rational points on the quartic curve. In particular, we obtain the following corollary.

\begin{corollary} \label{cor:quartic-count}
Let \(d \geq 1\) and let \(\pi_{1} , \pi_{2} , \pi _{3}  \in \mathcal{Z} _{d} \) be distinct. For any nonzero integers \(b_{i}\), there are only \(O(N^{o(1)})\) many \(\zeta \in \mathcal{Z} _{d} \) with \(B(\pi_{i} , \zeta) = b_{i} \).
\end{corollary}

The next lemma follows essentially by tracking more carefully where \(B(\pi,\zeta)\) comes from. Equation \eqref{eq:two-pairs} comes from the fact that if
\[
r ^{2} - s ^{2} = d q = v ^{2} - w ^{2} ,\qquad r ^{2} - v ^{2} = d' q = s ^{2} - w ^{2}
\]
then we have
\[
    (rw + sv)(rw - sv) = (rw) ^{2} - (sv)^{2} = - d d' q ^{2}
.\]
By tracking the distribution of the primes of \(d'\) to each term on the LHS more carefully, we find that for an \(N^{-o(1)}\) proportion of all root tuples \((r,s,v,w)\), \(d'\) does not contribute any odd primes to \(rw + sv\). Thus, for these tuples we have \(B(\pi,\zeta) \mid 2d\).

\begin{lemma} \label{lem:restricting-B}
For every \(\epsilon > 0\), we have
\[
E(A) \lesssim _{\epsilon} N^{\epsilon} \left( \left\lvert A \right\rvert ^{2} + \sum _{d \geq 1} \Big|\left\{ (\pi,\zeta) \in \mathcal{Z} _{d} ^{2} : B(\pi,\zeta) \mid 2d \right\}\Big|  \right)
.\]
\end{lemma}

\begin{proof} 
Recall that
\begin{equation} \label{eq:ea-reminder}
E(A)=|\left\{ (r,s,v,w) : r ^{2} - s ^{2} = v ^{2} - w ^{2} \right\}| \thicksim \left\lvert A \right\rvert ^{2} + \sum _{d \neq 0} \left\lvert \mathcal{Z} _{d}  \right\rvert ^{2}
\end{equation}
Solutions with \(r ^{2} - s ^{2} = 0\) or \( r ^{2} - v ^{2} = 0\) account for at most \(2 \left\lvert A \right\rvert ^{2}\) many solutions, so let us not count such solutions. Furthermore, the case \(r < s\) accounts for at most half of the solutions to \(E(A)\), so let us assume \(r > s\).

For some \(d' = d' (r,v)\), recall we have
\begin{equation} \label{eq:d-prime-primes}
(r - v) (r + v) = d' q = (s - w) (s + w),
\end{equation}
and, solving for \(rw - vs\),
\[
2(rw - vs) = (r - v)(s + w) - (r + v)(s - w)
.\]
The key point is that \(\gcd(r-v , d')\) can take at most \(\tau(\left\lvert d' \right\rvert) = O(N^{o(1)})\) values. Thus, there is some divisor \(\delta \mid d'\) for which
\[
\left\lvert \mathcal{Z} _{d'}  \right\rvert N^{- \epsilon} \lesssim _{\epsilon} |\left\{ (r,v) \in \mathcal{Z} _{d'}  : \gcd(r - v , d') = \delta \right\}| 
.\]
Squaring gives \((r,s,v,w)\) for which \(\gcd(r - v, d') = \gcd(s - w , d')\), and hence for which \(d' \mid 2(rw - vs)\). Thus, by (\ref{eq:ea-reminder}), 
\[
E(A) N^{- \epsilon} \lesssim _{\epsilon} \left\lvert A \right\rvert  ^{2} + \sum _{d' \neq 0} \Big|\left\{ ((r,v), (s,w)) \in \mathcal{Z} _{d'} ^{2} : d' \mid  2(rw - vs)  \right\}\Big| 
\]

\bigskip
We see that if \(d' \mid 2(rw - sv)\), then \(rw + sv \mid 2 d q ^{2}\). Calling \(\pi = (r,s)\) and \(\zeta = (v,w)\), referring back to Lemma \ref{lem:two-pairs}, we have
\[
e B(\pi ,\zeta) \mid 2 d \left( \frac{q}{U(\pi,\zeta)}  \right) ^{2}
,\]
and by the coprimality from Lemma \ref{lem:two-pairs}, we have \(B(\pi,\zeta) \mid 2d\).

Therefore,
\[
E(A) N^{- \epsilon} \lesssim _{\epsilon}  \left\lvert A \right\rvert ^{2} + \sum _{d \geq 1} \Big| \left\{ (\pi,\zeta) \in \mathcal{Z} _{d} ^{2} : B(\pi, \zeta)\mid 2d \right\}\Big|
,\]
as desired.
\end{proof}

From here we are essentially done since there are only \(\tau(2d) = O(N^{o(1)})\) many \(B(\pi, \zeta)\) to aggregate over. We can relate the bounds of Corollary \ref{cor:quartic-count} to the count above simply by H\"{o}lder's inequality. This gives the proof of Theorem \ref{thm:main}.

\begin{proof}[Proof of Theorem \ref{thm:main}]
From Section \ref{sec:Reductions}, we have reduced to the case when $\gcd(a,q)=1$ and either $q$ is odd or $q$ is even and all the roots of $A$ are the same residue modulo $4$. For \(d \geq 1\) and \(\zeta \in \mathcal{Z} _{d} \), let us write
\[
\deg (\zeta) = \Big|\left\{ \pi \in \mathcal{Z} _{d}  : B(\pi , \zeta) \mid  2 d  \right\}\Big|
,\]
so that
\begin{equation} \label{eq:degree-bound}
\sum _{d \geq 1} \Big|\left\{ (\pi,\zeta) \in \mathcal{Z} _{d} ^{2} : B(\pi, \zeta) \mid 2d \right\}\Big| = \sum _{d \geq 1} \sum _{\zeta \in \mathcal{Z} _{d} } \deg (\zeta).
\end{equation}
By Lemma \ref{lem:restricting-B}, we have $$E(A)\lesssim N^{o(1)}\left(|A|^2 + \sum_{d\ge 1}\sum_{\zeta\in \sZ_d}\deg(\zeta)\right).$$
By counting triples, we get
\[
\sum _{\zeta \in \mathcal{Z} _{d} } \deg (\zeta)^{3} \lesssim \left\lvert \mathcal{Z} _{d}  \right\rvert + \Big|\left\{ (\zeta, \pi_{1} ,\pi_{2} ,\pi_{3} ) : \pi_{i} \text{ distinct } ,~ B(\pi_{i} ,\zeta) \mid 2d   \right\}\Big|
,\]
where the \(\left\lvert \mathcal{Z} _{d}  \right\rvert \) term accounts for \(\zeta\) with \(O(1)\) degree, which may not have enough distinct terms. We apply Corollary \ref{cor:quartic-count}, using \(\tau(d) = O(N^{o(1)})\), and that there are \(O(\left\lvert \mathcal{Z} _{d}  \right\rvert ^{3}) \) choices of \(\pi_{i} \), we obtain
\[
\Big|\left\{ (\zeta, \pi_{1} ,\pi_{2} ,\pi_{3} ) : \pi_{i} \text{ distinct } ,~ B(\pi_{i} ,\zeta) \mid 2d   \right\}\Big| \lesssim   \left\lvert \mathcal{Z} _{d}  \right\rvert ^{3} N^{o(1)}
.\]
By H\"older's inequality,
\[
\sum _{\zeta \in \mathcal{Z} _{d} } \deg (\zeta) \leq \left( \sum _{\zeta \in \mathcal{Z} _{d} } \deg (\zeta) ^{3}  \right) ^{\frac{1}{3} } \left\lvert \mathcal{Z} _{d}  \right\rvert ^{\frac{2}{3} }
.\]
 Together, the previous inequalities give
\[
E(A) \lesssim N^{o(1)} \left( \left\lvert A \right\rvert ^{2} + \sum _{d \geq 1} \left\lvert \mathcal{Z} _{d}  \right\rvert ^{\frac{5}{3} } \right)
,\]
and by H\"older's inequality again,
\[
\sum _{d \geq 1} \left\lvert \mathcal{Z} _{d}  \right\rvert ^{\frac{5}{3} } \leq \left( \sum _{d \geq 1} \left\lvert \mathcal{Z} _{d}  \right\rvert  \right) ^{\frac{1}{3} } E(A) ^{\frac{2}{3} } \le |A|^{\frac{2}{3}}E(A)^{\frac{2}{3}}
.\] By bootstrapping the inequality, we have $$E(A)\lesssim N^{o(1)}|A|^2.$$
\end{proof}

\section{Counting Rational Points}\label{sec:CountingTheCurve}

Our counting lemma follows from known results. However, we have not seen it explicitly stated in the literature. Therefore, we state its proof for completeness.
\begin{lemma}\label{lem:CurveCount}
    Fix $\alpha, \beta, \gamma$ nonzero integers with $\max(|\alpha|, |\beta|, |\gamma|)< N^{O(1)}$. The number of rational points on the quartic $$\alpha x^4+\beta y^4=\gamma$$  is $O(N^{o(1)})$.
\end{lemma}

\begin{proof}
    Fix nonzero $\alpha,\beta, \gamma$ with $|\alpha|, |\beta|, |\gamma|< N^{O(1)}$ and let $J$ be the Jacobian variety of our curve $\alpha x^4+\beta y^4=\gamma$ and $r$ denote the rank of its group of rational points. By Silverman \cite[Corollary 2]{Silverman}, we have $$|\{(x,y)\in \Q^2 : \alpha x^4+\beta y^4 = \gamma\}|\lesssim 7^r.$$

Lachaud–Ritzenthaler \cite[Proposition 2.3]{LR} gives a \(\mathbb Q\)-isogeny from \(J\) to the product of the three quotients’ Jacobians \(E_1,E_2,E_3\) where these are the three elliptic curves with form $$E_i\; :\;Y^2=X^3+D_iX,$$ with
\[
(D_1,D_2,D_3)=\bigl(4\alpha^2\beta\gamma,\;4\alpha\beta^2\gamma,\;-4\alpha\beta\gamma^2\bigr).
\]
Hence, $r$ is the sum of the ranks of these curves. Munshi's rank bound 
\cite[Lemma~1(1)]{Munshi} gives
\[
 \operatorname{rank} E_i(\mathbb Q)
 \lesssim 1+\omega(4|\alpha\beta\gamma|\bigr).
\]
By the classical bound, $$7^{\omega(4|\alpha\beta\gamma|)}\lesssim (|\alpha\beta\gamma|)^{o(1)}\lesssim N^{o(1)}.$$
\end{proof}

\bibliographystyle{plain}
\bibliography{refRudin}

@article{BGP,
  author  = {Bombieri, E. and Granville, A. and Pintz, J.},
  title   = {Squares in arithmetic progressions},
  journal = {Duke Math. J.},
  year    = {1992},
  volume  = {66},
  pages   = {369--385},
  doi     = {10.1215/S0012-7094-92-06612-9},
  note    = {\href{https://doi.org/10.1215/S0012-7094-92-06612-9}{DOI}}
}

@article{BZ,
  author  = {Bombieri, E. and Zannier, U.},
  title   = {A note on squares in arithmetic progressions, {II}},
  journal = {Rend. Mat. Acc. Lincei (9)},
  year    = {2002},
  volume  = {13},
  pages   = {69--75},
  url     = {https://www.bdim.eu/item?id=RLIN_2002_9_13_2_69_0},
  note    = {\href{https://www.bdim.eu/item?id=RLIN_2002_9_13_2_69_0}{Online}}
}

@misc{Kravatskiy,
  author        = {Kravatskiy, A.},
  title         = {{Rudin}'s conjecture on squares in arithmetic progressions from the {\emph{abc}} conjecture},
  howpublished  = {\href{https://arxiv.org/abs/2611.37753}{arXiv:2611.37753}},
  year          = {2026},
  eprint        = {2611.37753},
  archivePrefix = {arXiv},
  url           = {https://arxiv.org/abs/2611.37753}
}

@incollection{LR,
  author    = {Lachaud, G. and Ritzenthaler, C.},
  title     = {On some questions of {Serre} on abelian threefolds},
  booktitle = {Algebraic Geometry and its Applications},
  publisher = {World Scientific},
  year      = {2008},
  pages     = {88--115},
  doi       = {10.1142/9789812793430_0005},
  note      = {\href{https://doi.org/10.1142/9789812793430_0005}{DOI}}
}

@article{Munshi,
  author  = {Munshi, R.},
  title   = {Density of rational points on elliptic fibrations},
  journal = {Acta Arith.},
  year    = {2007},
  volume  = {129},
  pages   = {63--70},
  doi     = {10.4064/aa129-1-5},
  note    = {\href{https://doi.org/10.4064/aa129-1-5}{DOI}}
}

@article{Rudin,
  author  = {Rudin, W.},
  title   = {Trigonometric series with gaps},
  journal = {J. Math. Mech.},
  year    = {1960},
  volume  = {9},
  pages   = {203--227},
  doi     = {10.1512/iumj.1960.9.59013},
  note    = {\href{https://doi.org/10.1512/iumj.1960.9.59013}{DOI}}
}

@article{Silverman,
  author  = {Silverman, J. H.},
  title   = {A uniform bound for rational points on twists of a given curve},
  journal = {J. London Math. Soc. (2)},
  year    = {1993},
  volume  = {47},
  pages   = {385--394},
  doi     = {10.1112/jlms/s2-47.3.385},
  note    = {\href{https://doi.org/10.1112/jlms/s2-47.3.385}{DOI}}
}

@misc{OpenAI2026abc,
  author       = {{OpenAI}},
  title        = {The {$abc$} conjecture},
  year         = {2026},
  month        = dec,
  howpublished = {OpenAI Math Release preprint},
  url          = {https://github.com/openai/math/blob/main/preprints/The-abc-conjecture-December-11-2026/paper.pdf}
}

@incollection{CillerueloGranville2007,
  author    = {Cilleruelo, J. and Granville, A.},
  title     = {Lattice points on circles, squares in
               arithmetic progressions and sumsets of squares},
  booktitle = {Additive Combinatorics},
  series    = {CRM Proceedings and Lecture Notes},
  volume    = {43},
  pages     = {241--262},
  publisher = {American Mathematical Society},
  address   = {Providence, RI},
  year      = {2007},
  eprint    = {math/0608109},
  archivePrefix = {arXiv}
}

@article{BourgainDemeter2018,
  author  = {Bourgain, J. and Demeter, C.},
  title   = {On the number of {$k$}th powers inside
             arithmetic progressions},
  journal = {arXiv preprint arXiv:1811.11919},
  year    = {2018},
  url     = {https://arxiv.org/abs/1811.11919}
}

@article{Demeter2026,
  author  = {Demeter, C.},
  title   = {Sharp {$\Lambda(4)$} for squares},
  journal = {arXiv preprint arXiv:2612.12411},
  year    = {2026},
  url     = {https://arxiv.org/abs/2612.12411}
}

@book{ErdosGraham1980,
  author    = {Erd{\H{o}}s, P. and Graham, R. L.},
  title     = {Old and new problems and results in combinatorial number theory},
  series    = {Monographies de L'Enseignement Math{\'e}matique},
  volume    = {28},
  publisher = {L'Enseignement Math{\'e}matique},
  address   = {Geneva},
  year      = {1980}
}

@article{HajduPapp2022,
  author  = {Hajdu, L. and Papp, {\'A}.},
  title   = {Uniform bounds for the number of powers in arithmetic progressions},
  journal = {Rev. Real Acad. Cienc. Exactas Fis. Nat. Ser. A Mat.},
  volume  = {116},
  pages   = {Article 169},
  year    = {2022},
  doi     = {10.1007/s13398-022-01313-6}
}

@misc{Cheng2026,
  author = {Cheng, L.},
  title  = {Proof of the {Bombieri--Granville--Pintz} conjecture},
  year   = {2026},
  note   = {Preprint},
  url    = {https://www.alphaxiv.org/abs/2612.bcg}
}

@misc{Nilsson2026Powers,
  author = {Nilsson, W.},
  title  = {The eventual maximum of powers in arithmetic progressions},
  year   = {2026},
  note   = {Preprint, certXiv:2612.00101v2},
  url    = {https://certxiv.org/abs/certxiv:2612.00101v2}
}

@misc{WangXiong2026,
  author        = {Wang, M. and Xiong, Y.},
  title         = {Fourth moments of trigonometric polynomials
                   with square frequencies},
  year          = {2026},
  eprint        = {2612.14403},
  archivePrefix = {arXiv},
  primaryClass  = {math.CA}
}

@misc{Lewko2026,
  author        = {Lewko, M.},
  title         = {The {$\Lambda(4)$} constant of the squares},
  year          = {2026},
  eprint        = {2612.14190},
  archivePrefix = {arXiv},
  primaryClass  = {math.NT}
}

@article{Chang2004,
  author  = {Chang, M.},
  title   = {On problems of {E}rd{\H{o}}s and {R}udin},
  journal = {J. Funct. Anal.},
  volume  = {207},
  number  = {2},
  pages   = {444--460},
  year    = {2004},
  doi     = {10.1016/S0022-1236(03)00073-9},
}

\end{document}